\documentclass[a4paper, twoside, 10pt,reqno]{amsart}
\usepackage[a4paper, left=2.5cm,top=2.5cm,right=2.5cm,bottom=2.5cm]{geometry}
\usepackage[english]{babel}
\usepackage{ragged2e}
\usepackage{amsmath}
\usepackage{mathtools}
\usepackage{xcolor}
\usepackage{amsfonts}
\usepackage{amsthm}
\usepackage{comment}
\usepackage{setspace}
\usepackage[
    colorlinks=true,
    linkcolor=blue,
    citecolor=blue,
    urlcolor=blue
]{hyperref}
\newtheorem{teo}{Theorem}[section]

\newtheorem{prop}[teo]{Proposition}
\newtheorem{cor}[teo]{Corollary}

\newtheorem{rmk}[teo]{Remark}
\newcommand{\hh}{\mathbb{H}^2}
\newcommand{\hr}{\mathbb{H}^2\times\mathbb{R}}
\newcommand{\R}{\mathbb{R}}

\newcommand{\E}{\mathbb{E}^3}
\newcommand{\Ric}{\text{Ric}}
\newcommand{\tr}{\text{tr}}
\newcommand{\Nil}{\text{Nil}_3}

\title{ An Overdetermined Heat Equation in $\E(\kappa,\tau)$ Spaces}
\author{Ana Menezes, Barbara Nelli and Carolina Ruviaro}
\date{}

\address{Ana Menezes\\
Department of Mathematics, Princeton University, USA}
\email{amenezes@math.princeton.edu}

\address{Barbara Nelli\\
Universit\`a degli Studi dell'Aquila, Italy}

\email{barbara.nelli@univaq.it}

\address{Carolina Ruviaro\\
Instituto de Matem\'atica Pura e Aplicada (IMPA), Brazil
}
\email{carolinaruviaro@gmail.com}

\begin{document}
\raggedbottom
\setstretch{1.25}

\begin{abstract}
Consider a solution to the heat equation on a domain $\Omega\subset \E(\kappa, \tau)$ with initial temperature $1$ in $\Omega$ and $0$ in its complement. We say that $\Omega$ has the $\frac12$-property if such solution assumes the value $\frac12$ on the boundary $\partial\Omega$ for all positive times. In this paper, we classify the domains with connected boundary that have the $\frac12$-property  in the homogeneous three-manifolds $\mathbb{E}^3(\kappa,\tau)$ with $\kappa-4\tau^2\neq0$: $\mathbb{S}^2\times\mathbb{R}$, $\mathbb{H}^2\times\mathbb{R}$, the Heisenberg space, the Berger spheres and $\widetilde{\mathrm{PSL}}_2(\mathbb{R})$. We show that the boundary of a $\frac12$-domain is either totally geodesic or  an embedded minimal surface ruled by horizontal geodesics. This work was inspired by the paper by A.  Bisterzo and  A. Savo \cite{bisterzo2025rigidity} where they proved the analogous results in space forms.
\end{abstract}

\maketitle
\justifying

\section{Introduction}
Let $M$ be a stochastically complete Riemannian manifold and $\Omega\subset M$ be a possibly unbounded domain. Consider the following initial value problem 
\begin{equation}\label{eq:cauchy-intro}
\begin{cases}
\left(\dfrac{\partial}{\partial t}+\Delta\right)u_C=0 & \text{in } (0,+\infty)\times M,\\[2mm]
u_C=\chi_\Omega & \text{on } \{0\}\times M,
\end{cases}
\end{equation}

\noindent where $\Delta$ is the Laplace-Beltrami operator and  $\chi_\Omega$ is the characteristic function of $\Omega$. Stochastic completeness of $M$ 
guarantees that this problem has at most one bounded solution $u_C=u_C(t,x)$ called the \emph{Cauchy temperature} of $\Omega$ (see \cite{bisterzo2025rigidity} and the references therein). 

It is known that the Cauchy temperature of any smooth domain $\Omega$ tends to $\frac 12$  as $t\to0^+$  at any  boundary point. Hence, it is natural to ask for which domains the boundary temperature  is $\frac 12$ for all times,  that is:
\begin{equation}\label{eq:half-intro}
u_C(t,x)=\tfrac12\qquad\text{for all } t>0 \text{ and } x\in\partial\Omega .
\end{equation}

We say that a  domain satisfying \eqref{eq:half-intro} has the {\em $\frac 12$-property} or is a  \emph{$\frac12$-domain}. Condition \eqref{eq:half-intro} is an overdetermined condition for the heat equation, and it is expected to impose strong restrictions on the shape of $\partial\Omega$. For instance, in ${\mathbb R}^3$, the boundary of a $\frac12$-domain is either a plane or a helicoid  \cite{CSU23}. In a general 3-dimensional space form,  the boundary of a $\frac12$-domain has been classified by Bisterzo and Savo \cite{bisterzo2025rigidity} with a  different method from \cite{CSU23}: the possible boundaries for a $\frac12$-domain are either totally geodesic surfaces or  embedded minimal helicoids (the Clifford torus in $\mathbb S^3$ and the embedded minimal hyperbolic helicoids in $\mathbb H^3$).

In this paper, we classify $\frac12$-domains in the homogeneous three-manifolds 
$\mathbb E^3(\kappa,\tau)$ with isometry group of dimension four.  These spaces are Riemannian submersions $\pi\colon\mathbb E^3(\kappa,\tau)\to M^2(\kappa)$ with constant bundle curvature $\tau$ over the simply connected surface of constant curvature $\kappa$. They  carry a unit Killing vector field $\xi$ tangent to the fibres of the submersion, and characterized by the equation $\nabla_X\xi=\tau\,X\times\xi$. If  $\kappa-4\tau^2=0$, we recover the two space forms $\mathbb R^3$ and $\mathbb S^3$;  if  $\kappa-4\tau^2\neq0$, we get the product spaces $\mathbb S^2\times\mathbb R$ and $\mathbb H^2\times\mathbb R$ ($\tau=0$), the Heisenberg space $\mathrm{Nil}_3$ ($\kappa=0$), the Berger spheres ($\kappa>0$) and $\widetilde{\mathrm{PSL}}_2(\mathbb R)$ ($\kappa<0$). All $\mathbb E^3(\kappa,\tau)$ are complete with Ricci curvature bounded from below; in particular, they are stochastically complete. (For a more complete description of the spaces $\mathbb E^3(\kappa,\tau)$, see \cite{Daniel07}).

Our main result is the following:

\begin{teo}\label{thm:main-intro}

Let $\Omega\subset\mathbb E^3(\kappa,\tau)$, $\kappa-4\tau^2\neq0$, be a smooth domain with nonempty connected boundary $\Sigma \coloneqq \partial\Omega$. Then $\Omega$ has the $\frac12$-property if, and only if, up to an ambient isometry, $\Sigma$ is one of the following surfaces:
\begin{enumerate}
\item[\rm(i)] In $\mathbb S^2\times\mathbb R$: a horizontal slice, a vertical cylinder over a great circle, or a helicoid $\mathcal H_a$.
\item[\rm(ii)] In $\mathbb H^2\times\mathbb R$: a horizontal slice, a vertical plane over a complete geodesic, or a helicoid of elliptic, parabolic or hyperbolic type.
\item[\rm(iii)] In $\mathrm{Nil}_3$: a vertical plane, a horizontal umbrella $\{z=0\}$, a helicoid $\mathcal H_\lambda$, or the hyperbolic paraboloid $\{z=-xy/2\}$.
\item[\rm(iv)] In a non-round Berger sphere: one of the three embedded surfaces $\Sigma_\alpha$, $\alpha\in\{-1,0,1\}$, generated by the real horizontal great circle under the action of the one-parameter group of isometries $(z_1,z_2)\mapsto(e^{i\alpha s}z_1,e^{is}z_2)$.
\item[\rm(v)] In $\widetilde{\mathrm{PSL}}_2(\mathbb R)$: a vertical plane, or model surfaces of elliptic, parabolic or hyperbolic type.

\end{enumerate}
\end{teo}

The surfaces $\mathcal H_a$ in $\mathbb S^2\times\mathbb R$, $\mathcal H_\lambda$ in $\mathrm{Nil}_3$ and $\Sigma_\alpha$ in the Berger sphere are described in the corresponding sections.

In order to prove our result, we follow the strategy of Bisterzo and Savo \cite{bisterzo2025rigidity}, where they provided a geometric criterion to determine whether a domain has the $\frac12$-property (see Theorem \ref{1/2 criterion}). To apply this criterion, we first have to obtain the candidate domains, and for that, we need to understand the analytical properties of the Cauchy temperature of $\frac12$-domains and what they imply geometrically.

The Cauchy temperature  $u_C$ of a $\frac12$-domain $\Omega$  is related to the Dirichlet temperature $u_D$ of $\Omega$ (which has boundary condition $u_D=1$ on $\{0\}\times\Omega$ and $u_D=0$ on $(0,+\infty)\times\partial\Omega$) by $u_D=2u_C-1$ and, as $t\to0$, the normal derivative of $u_D$ along $\partial\Omega$ admits an asymptotic expansion given by
\[\frac{\partial u_D}{\partial N}(t,x)\sim \frac1{\sqrt{\pi t}}+\sum_{k\ge0}\gamma_k(x)\,t^{k/2},\]
where the coefficients $\gamma_k$ are local invariants of the boundary (they are computed by a  recursive procedure detailed in \cite[Section~4]{bisterzo2025rigidity}). Then, comparing the expansions relative to $\Omega$ and to its complement, we conclude that the  $\frac12$-property 
forces all even coefficients to vanish: $\gamma_{2n}=0$ for every $n$. The first coefficient $\gamma_0$ is a multiple of the mean curvature of the boundary, which gives minimality for the boundary of $\frac12$-domains. From this observation, we already conclude that any candidate domain should have minimal boundary. Since the list of minimal surfaces is infinitely large, we should use the other coefficients to narrow down the candidate domains.

In a space form, $\gamma_2$ vanishes identically along any minimal surface, so the extra information needed is found in the expression of $\gamma_4$, which is  a fourth-order equation. 
However, in  $\mathbb E^3(\kappa,\tau)$ with $\kappa-4\tau^2\neq0$, the invariant  $\gamma_2$ is nontrivial and we are able to use it to get more geometric information about the candidate domains. In fact, in  $\mathbb E^3(\kappa,\tau)$ with $\kappa-4\tau^2\neq0$, we show that (see Proposition \ref{prop:half-domain-necessary}) 
  $$\gamma_2={\frac{1}{4}}(\kappa-4\tau^2)\,\langle ST,T\rangle,$$
where  $T=\xi-\nu N$  is the tangent component of $\xi$ to $\partial\Omega$,  $\nu=\langle N,\xi\rangle$  is the angle function, and $S$ is the shape operator of $\partial\Omega$. Hence, $\gamma_2=0$ is equivalent to $\langle ST,T\rangle=0$ and, in Proposition \ref{prop:half-domain-necessary}, we show that this implies that $\partial\Omega$ is locally ruled by horizontal geodesics. Then, using the already known classification of geodesically ruled minimal surfaces in $\mathbb E^3(\kappa,\tau)$, we were able to get a concise list of candidates that might have the $\frac12$-property. After checking that each of these candidate surfaces indeed satisfies the criterion stated in Theorem \ref{1/2 criterion}, we obtained the precise list of $\frac12$-domains in each of the spaces $\mathbb E^3(\kappa,\tau)$ with $\kappa-4\tau^2\neq0$.

The paper is organized as follows. In Section~\ref{sec:setting}, we introduce some notation in the spaces $\mathbb E^3(\kappa,\tau)$, describe their canonical frames and curvature, and compute the normal derivatives of the mean curvature of parallel surfaces. We also prove that the boundary of every $\frac12$-domain is a minimal surface locally  ruled by horizontal geodesics. In Sections~\ref{sec:nil}-\ref{sec:psl}, we consider the five ambient spaces separately.  In each case we recall the classification of ruled minimal surfaces, determine which models are embedded and verify the hypotheses of Theorem \ref{1/2 criterion} for each of them.

\section{Setting and Notation}
\label{sec:setting}
Consider the two-parameter family of homogeneous three-manifolds $\mathbb{E}^3(\kappa,\tau)$. Each of these spaces admits a Riemannian fibration $\pi \colon \  \mathbb{E}^3(\kappa,\tau) \rightarrow \mathbb{M}^2(\kappa)$ over the simply connected complete surface $\mathbb{M}^2(\kappa)$ of constant curvature $\kappa$, with constant bundle curvature $\tau$. In local coordinates $(x_1,x_2,x_3)$ adapted to the fibration, so that
$\pi(x_1,x_2,x_3)=(x_1,x_2),$
the metric is given by
 \[g = \lambda^2(dx_1^2 + dx_2^2) + (\tau\lambda(x_2dx_1-x_1dx_2)+dx_3)^2,\] where \[\lambda =\dfrac{1}{1+\frac{\kappa}{4}(x_1^2+x_2^2)}.\]

 For $\kappa\geq0$, the horizontal coordinates $(x_1,x_2)$ range over $\mathbb R^2,$ whereas for  $\kappa <0$ they range over the disk $\mathbb{D}\left(\frac{2}{\sqrt{-\kappa}}\right )$. Each space $\mathbb{E}^3(\kappa,\tau)$ admits a distinguished unit Killing vector field $\xi$, called the vertical vector field, which is tangent to the fibers of $\pi$. In the above coordinates, it is given by \[\xi \coloneq \dfrac{\partial}{\partial x_3}.\] 
The bundle curvature $\tau$ is characterized by 
$$\nabla_X \xi = \tau\, X \times \xi,$$
for every vector field $X$.

Depending on the values of the pair $(\kappa,\tau)$, the spaces $\E(\kappa,\tau)$ are classified as follows: 
\begin{enumerate}
    \item[I)] If $\kappa-4\tau^2 =0,$ then $\E(\kappa,\tau)$ is the Euclidean three-space $\mathbb R^3$ when $\kappa=0$, and a round three-sphere of constant sectional curvature $\tau^2=\kappa/4$ when $\kappa>0$.
    \item[II)] Assume that $\kappa-4\tau^2 \neq 0$. If $\tau=0,$ then $\E(\kappa,0)=\mathbb M^2(\kappa)\times\mathbb R$, with the product metric. If $\tau \neq0$, then $\E(\kappa,\tau)$ is:
    \begin{enumerate}
        \item[i)] the Heisenberg group if $\kappa =0$,
        \item[ii)] a non-round Berger sphere if $\kappa>0$,
        \item[iii)] the universal cover of $\text{PSL}_2(\R)$ if $\kappa <0$.
    \end{enumerate}
\end{enumerate}

\medskip

\noindent\textbf{\boldmath Canonical Frames and Curvature in ${\mathbb E}^3(\kappa,\tau)$:} In each ${\mathbb E}^3(\kappa,\tau),$ we consider the canonical orthonormal frame $\{E_1,E_2,E_3\}$  which depends on whether $\tau$ vanishes or not. In both cases, $E_3=\xi$ and we choose the orientation for which $\{E_1,E_2,E_3\}$ is positively oriented.

\noindent\textbf{\boldmath The Case $\tau\neq0$.}
The local canonical orthonormal frame is given by
$$
\begin{aligned}
E_1
&=\lambda^{-1}\left(
\cos\left(\frac{\kappa x_3}{2\tau}\right)\frac{\partial}{\partial x_1}
+\sin\left(\frac{\kappa x_3}{2\tau}\right)\frac{\partial}{\partial x_2}
\right)+\tau\left(
x_1\sin\left(\frac{\kappa x_3}{2\tau}\right)
-x_2\cos\left(\frac{\kappa x_3}{2\tau}\right)
\right)\frac{\partial}{\partial x_3},\\
E_2
&=\lambda^{-1}\left(
-\sin\left(\frac{\kappa x_3}{2\tau}\right)\frac{\partial}{\partial x_1}
+\cos\left(\frac{\kappa x_3}{2\tau}\right)\frac{\partial}{\partial x_2}
\right)+\tau\left(
x_1\cos\left(\frac{\kappa x_3}{2\tau}\right)
+x_2\sin\left(\frac{\kappa x_3}{2\tau}\right)
\right)\frac{\partial}{\partial x_3},\\
E_3&=\xi=\frac{\partial}{\partial x_3}.
\end{aligned}
$$
Its Lie brackets are determined by
$$
[E_1,E_2]=2\tau E_3,\qquad
[E_2,E_3]=\frac{\kappa}{2\tau}E_1,\qquad
[E_3,E_1]=\frac{\kappa}{2\tau}E_2,
$$
and the corresponding Levi-Civita connection is given by
$$
\begin{aligned}
\nabla_{E_1}E_1&=0,
&\nabla_{E_2}E_1&=-\tau E_3,
&\nabla_{E_3}E_1&=\frac{\kappa-2\tau^2}{2\tau}E_2,\\
\nabla_{E_1}E_2&=\tau E_3,
&\nabla_{E_2}E_2&=0,
&\nabla_{E_3}E_2&=-\frac{\kappa-2\tau^2}{2\tau}E_1,\\
\nabla_{E_1}E_3&=-\tau E_2,
&\nabla_{E_2}E_3&=\tau E_1,
&\nabla_{E_3}E_3&=0.
\end{aligned}
$$

\medskip
\noindent\textbf{\boldmath The Case $\tau=0$.}
In this case, ${\mathbb E}^3(\kappa,0)=\mathbb M^2(\kappa)\times\mathbb{R}$, with the metric $g=\lambda^2(dx_1^2+dx_2^2)+dx_3^2.$
The local canonical orthonormal frame is
$$
E_1=\lambda^{-1}\frac{\partial}{\partial x_1},\qquad
E_2=\lambda^{-1}\frac{\partial}{\partial x_2},\qquad
E_3=\xi=\frac{\partial}{\partial x_3}.
$$
The Lie bracket relations are
$$
[E_1,E_2]=\frac{\kappa}{2}(x_1E_2-x_2E_1),\qquad
[E_1,E_3]=[E_2,E_3]=0,
$$
and the Levi-Civita connection is given by
$$
\begin{aligned}
\nabla_{E_1}E_1&=\frac{\kappa x_2}{2}E_2,
&\nabla_{E_2}E_1&=-\frac{\kappa x_1}{2}E_2,
&\nabla_{E_3}E_1&=0,\\
\nabla_{E_1}E_2&=-\frac{\kappa x_2}{2}E_1,
&\nabla_{E_2}E_2&=\frac{\kappa x_1}{2}E_1,
&\nabla_{E_3}E_2&=0,\\
\nabla_{E_1}E_3&=0,
&\nabla_{E_2}E_3&=0,
&\nabla_{E_3}E_3&=0.
\end{aligned}
$$
In particular, $\xi$ is parallel.

\medskip
\noindent\textbf{Curvature Identities.}
We use the following sign convention for the Riemann curvature tensor:
$$
R(X,Y)Z
=\nabla_X\nabla_YZ-\nabla_Y\nabla_XZ-\nabla_{[X,Y]}Z.
$$
Using the connection formulas in the corresponding case, we obtain the following relations for the sectional curvature:
$$
K(E_1,E_2)=\kappa-3\tau^2,\qquad
K(E_1,E_3)=K(E_2,E_3)=\tau^2.
$$
With respect to $\{E_1,E_2,E_3\}$, the Ricci tensor has matrix
\begin{equation}
[\Ric]_{\{E_1,E_2,E_3\}}
=\begin{pmatrix}
\kappa-2\tau^2&0&0\\
0&\kappa-2\tau^2&0\\
0&0&2\tau^2
\end{pmatrix}.
\label{ric_matrix}
\end{equation}
We will also use the identities
\begin{equation}
R(E_3,E_i)E_3=-\tau^2E_i,\ \
R(E_3,E_i)E_i=\tau^2E_3,\ \
R(E_3,E_i)E_j=0,
\label{eq.curv.ident}
\end{equation}
for $i,j\in\{1,2\}$ with $i\neq j$. These formulas hold for all $\tau$;
when $\tau=0$, all curvature terms involving the vertical direction vanish
by the product structure.

\medskip
\noindent\textbf{Objects of Study.} Let $\Omega\subset \E(\kappa,\tau)$ be a smooth domain with embedded and connected boundary $\Sigma \coloneq \partial\Omega$. Let $U$ be a tubular neighborhood of $\Sigma$ on which the signed distance function $\rho$ to $\Sigma$ is smooth. We choose the sign of $\rho$ so that $\rho=0 \mbox{ on } \Sigma \mbox{ and } \rho>0 \mbox{ on } \Omega\cap U.$ For $r$ sufficiently close to $0,$ let $\Sigma_r\coloneq \rho^{-1}(r).$ Then  $N \coloneq \nabla \rho$ is a smooth unit vector field on $U$ normal to each $\Sigma_r$. In particular, $N\vert_{\Sigma}$ is the  unit normal to $\Sigma$ pointing into $\Omega.$

Relative to the canonical orthonormal frame $\{E_1,E_2,E_3=\xi\}$, we write $N = \nu_1E_1 + \nu_2E_2 + \nu_3E_3$ and  set  $\nu \coloneq \nu_3 = \langle N, E_3 \rangle = \langle N,\xi \rangle.$ The tangential component of $\xi$ along the level sets of $\rho$ is  $T \coloneq \xi - \nu N,$ and therefore $\vert T \vert^2 = 1-\nu^2$.

Every vector field $X$ on $U$ decomposes uniquely as $X = \bar{X} + \langle X,N\rangle N,$ where $\bar{X}$ is tangent to the level sets of $\rho.$ Since $N=\nabla\rho$ and $|N|=1$, we obtain $\nabla_NN=0$. We extend the shape operators of the level sets of $\rho$ to vector fields on $U$ by setting 
$$S(X) = -\nabla_{X}N= -\nabla_{\overline{X}}N.$$
 In particular, $S(N)=0$, and the restriction of $S$ to $T\Sigma_r$ is the shape operator of $\Sigma_r$ with respect to $N$. We denote by $\eta \coloneq \text{tr}(S)$ the {\it unnormalized  mean curvature of the level sets of $\rho$}.
 
 Throughout the paper, $\Delta$ denotes the positive Laplace-Beltrami operator in ${\mathbb E}^3(\kappa,\tau)$. An overbar will indicate the corresponding intrinsic operator on the level sets of $\rho.$ Thus $\overline\nabla$ denotes the induced connection and, when applied to a function, the tangential gradient, while $\overline\Delta$ denotes the tangential Laplace-Beltrami operator.

Finally, for a smooth function $f$ and a tensor field $A$ on $U$, we use the notation 
$$
f^\prime\coloneq N(f), \ \  A^\prime\coloneq \nabla_N A.
$$

\subsection{Normal Derivatives of the Mean Curvature}
\label{subsec:normal-derivatives}

On the tangent spaces of the level sets of $\rho$, let $J$ denote the rotation by $\pi/2$ defined by
$$JX:=N \times X.$$

\begin{prop}\label{eta''}
In $E^3(\kappa,\tau)$, throughout $U$, the first two normal derivatives of $\eta=\tr(S)$ satisfy 
\begin{enumerate}
\item[i)] $ \eta'=\tr (S^2)+\kappa-2\tau^2 -(\kappa-4\tau^2)\nu^2,$
and
\item[ii)] $\eta'' =2\tr (S^3) +2\bigl[(\kappa-3\tau^2)(1-\nu^2)+\tau^2\nu^2\bigr]\eta -2(\kappa-4\tau^2)\langle ST,T\rangle.$
\end{enumerate}
In particular, if $\Sigma$ is minimal, then along $\Sigma$,
$$
\eta''=-2(\kappa-4\tau^2)\langle ST,T\rangle.
$$
\end{prop}

\begin{proof}
Define the operator $R_N$ by
$$
R_N(X):=R(X,N)N.
$$
With our convention $S(X)=-\nabla_XN$, the Riccati equation is
$$
S'=\nabla_NS=S^2+R_N.
$$
Indeed,
$$
\begin{aligned}
(\nabla_NS)(X)
&=\nabla_N(S(X))-S(\nabla_NX)\\
&=-\nabla_N\nabla_XN-S(\nabla_NX)\\
&=R_N(X)+\nabla_{[X,N]}N-S(\nabla_NX)\\
&=R_N(X)-S([X,N])-S(\nabla_NX)\\
&=R_N(X)-S(\nabla_XN)\\
&=R_N(X)+S^2(X),
\end{aligned}
$$
where we used $\nabla_NN=0$.

Since covariant differentiation commutes with contraction,  taking the trace of the Riccati equation yields
$$
\eta'=\tr (S')
=\tr (S^2)+\Ric(N,N).
$$
Writing $N=\nu_1E_1+\nu_2E_2+\nu E_3$ and using the fact that  $\nu_1^2+\nu_2^2=1-\nu^2$, we obtain from \eqref{ric_matrix} the expression
$$\Ric(N,N) =(\kappa-2\tau^2)(1-\nu^2)+2\tau^2\nu^2 =\kappa-2\tau^2-(\kappa-4\tau^2)\nu^2.$$
This proves \textnormal{i)}.

We next show that $\nu' = 0$. In fact, since $\nu = \langle \xi,N\rangle$ and $\nabla_NN=0$, we have $$\nu' = \langle \nabla_N\xi, N \rangle+ \langle \xi,\nabla_N N\rangle=  \langle \nabla_N\xi, N \rangle=\tau\langle N\times\xi, N\rangle=0.$$

Differentiating \textnormal{i)} and using the Riccati equation, we obtain
\begin{equation}
\eta''=2\tr(SS')=2\tr (S^3)+2\tr (SR_N).
\label{eq:eta''}
\end{equation}
It remains to compute $\tr (SR_N)$.

On the open set where $T\neq0$, set
$$
e_1:=\frac{T}{|T|},\qquad e_2:=Je_1.
$$
Then $\{e_1,e_2\}$ is an orthonormal frame tangent to the level sets of
$\rho$. The curvature identities (\ref{eq.curv.ident}) give
$$
R(E_3,N)N =\tau^2\bigl[(\nu_1^2+\nu_2^2)E_3 -\nu\nu_1E_1-\nu\nu_2E_2\bigr]=\tau^2(E_3-\nu N) =\tau^2T.
$$
Hence,
$$
R_N(e_1)
=\frac{1}{|T|}R(T,N)N
=\frac{1}{|T|}R(E_3,N)N
=\tau^2e_1.
$$
The operator $R_N$ is self-adjoint, preserves $N^\perp$ and vanishes on
$N$. Consequently, $e_2$ is also an eigenvector, with eigenvalue $\operatorname{Ric}(N,N)-\tau^2$. Thus
$$
R_N(e_2)
=\bigl[(\kappa-3\tau^2)(1-\nu^2)+\tau^2\nu^2\bigr]e_2.
$$
Using $S(N)=0$, we have
$\eta=\langle Se_1,e_1\rangle+\langle Se_2,e_2\rangle$. Therefore,
$$
\begin{aligned}
\tr (SR_N)
&=\tau^2\langle Se_1,e_1\rangle+\bigl[(\kappa-3\tau^2)(1-\nu^2)+\tau^2\nu^2\bigr]\langle Se_2,e_2\rangle\\
&=\bigl[(\kappa-3\tau^2)(1-\nu^2)+\tau^2\nu^2\bigr]\eta-(\kappa-4\tau^2)(1-\nu^2)\langle Se_1,e_1\rangle.
\end{aligned}
$$
Since $T=|T|e_1$ and $|T|^2=1-\nu^2$, this becomes
\begin{equation}\label{eq:trace-SRN}
\begin{aligned}
\tr (SR_N)
&=\bigl[(\kappa-3\tau^2)(1-\nu^2)+\tau^2\nu^2\bigr]\eta-(\kappa-4\tau^2)\langle ST,T\rangle.
\end{aligned}
\end{equation}

At a point where $T=0$, we have $N=\pm E_3$ and $\nu^2=1$.
The same curvature identities give
$$
\left.R_N\right|_{N^\perp}=\tau^2\operatorname{Id}_{N^\perp},
$$
and hence $\tr(SR_N)=\tau^2\eta$.
This coincides with the right-hand side of \eqref{eq:trace-SRN} at points where $T(p)=0$ (and $\nu^2=1$), so that
identity holds throughout $U$. Substituting it into \eqref{eq:eta''} we prove \textnormal{ii)}.

Finally, if $\Sigma$ is minimal, $\tr(S)=0$ along $\Sigma$. The restriction $S|_{T\Sigma}$ therefore has eigenvalues $\mu$ and $-\mu$, while $S(N)=0$.  Consequently, $\tr(S^3)=\mu^3+(-\mu)^3=0$
along $\Sigma$, and $ii)$ gives
    $$\eta'' = -2(\kappa - 4 \tau^2)\langle ST,T \rangle .$$
\end{proof}

\subsection{Boundary Surfaces of \texorpdfstring{$\frac12$}{1/2}-Domains}
\label{subsec:half-domain-boundaries}

Let $M\coloneqq \E(\kappa,\tau)$. These spaces are stochastically complete,
since they are geodesically complete and their Ricci curvature is
bounded below. 

Following \cite{bisterzo2025rigidity}, the \emph{Cauchy temperature}
associated with a smooth domain $\Omega\subset M$ is the unique
bounded solution $u_C=u_C(t,x)$ of the initial-value problem
$$
\begin{cases}
\displaystyle
\left(\frac{\partial}{\partial t}+\Delta\right)u_C=0 & \text{in }(0,+\infty)\times M,\\
u_C=\chi_\Omega & \text{on }\{0\}\times M,
\end{cases}
$$
where $\Delta$ is the positive Laplace-Beltrami operator and $\chi_\Omega$ is the characteristic function of $\Omega$, equal
to $1$ on $\Omega$ and $0$ on $M\setminus\Omega$.

We say that $\Omega$ has the \emph{$\frac12$-property}, or that $\Omega$ is a \emph{$\frac12$-domain}, if its Cauchy temperature satisfies
$$
u_C(t,x)=\frac12
\qquad\text{for every }t>0\text{ and }x\in\partial\Omega.
$$

We write
$$
\Omega_+:=\Omega,
\qquad
\Omega_-:=M\setminus\overline{\Omega},
\qquad
\Sigma:=\partial\Omega_+=\partial\Omega_-.
$$
As in the previous section, $\Sigma$ is assumed to be smooth, embedded and connected. We also fix $N$ as its inward unit normal relative to $\Omega_+$.

Recall that $\xi=T+\nu N$ and $JX=N\times X$ for $X\in T\Sigma$. For every vector field $X$ tangent to $\Sigma$, the bundle-curvature identity gives
$$
\nabla_X\xi =\tau X\times T-\tau\nu JX.
$$
On the other hand, 
\begin{align*}
    \nabla_X \xi &= \nabla_X T + \nu \nabla_X N + X(\nu) N\\
    &= \left(\overline{\nabla}_X T + \langle SX,T\rangle N \right)-\nu S(X) + X(\nu )N \\
    &= \left(\overline{\nabla}_X T  -\nu S(X) \right) + \left(X(\nu ) + \langle SX,T\rangle \right)N.
\end{align*}
Since $X\times T$ is either identically zero or normal to $\Sigma$, comparison of the tangential
components yields
\begin{equation}
\overline{\nabla}_XT=\nu\bigl(S(X)-\tau JX\bigr).
\label{eq:nablaT}
\end{equation}

We are now able to establish a geometric consequence of the condition $\langle ST,T\rangle=0$. 

\begin{prop}
\label{prop:geodesic-direction}
Let $\Sigma\subset \E(\kappa,\tau)$ be an oriented minimal surface satisfying $\langle ST,T\rangle=0$. On the open set $A\coloneqq \{p\in\Sigma:T(p)\neq0\},$
define $e_1=\frac{T}{|T|}$ and $e_2=Je_1. $
Then, $\nabla_{e_2}e_2=0$ in $A$.
\end{prop}

\begin{proof}
Since $\langle ST,T\rangle=0$ and $\Sigma$ is minimal,
$$
\langle Se_1,e_1\rangle=0,
\qquad
\langle Se_2,e_2\rangle
=\operatorname{tr}(S)-\langle Se_1,e_1\rangle=0.
$$
Then \eqref{eq:nablaT} implies
$$
\bigl\langle\overline{\nabla}_{e_2}T,e_2\bigr\rangle
=\nu\bigl(\langle Se_2,e_2\rangle
-\tau\langle Je_2,e_2\rangle\bigr)=0.
$$
Differentiating $\langle T,e_2\rangle=0$, we obtain
$$
\bigl\langle T,\overline{\nabla}_{e_2}e_2\bigr\rangle=0.
$$
Moreover, $\langle e_2, \overline{\nabla}_{e_2}e_2\rangle=0$. Since $T$ and $e_2$ span the tangent plane on $A$, it follows that $\overline{\nabla}_{e_2}e_2=0$. Finally, the Gauss formula gives
$$
\nabla_{e_2}e_2
=\overline{\nabla}_{e_2}e_2+\langle Se_2,e_2\rangle N=0.
$$
\end{proof}

\begin{cor}
\label{cor:horizontal-rulings}
Let $\Sigma\subset \E(\kappa,\tau)$ be an oriented minimal surface
satisfying $\langle ST,T\rangle=0$. Then every point of $A\coloneqq\{p\in\Sigma:T(p)\neq0\}$ has a neighborhood ruled by horizontal geodesics
of $\E(\kappa,\tau)$.
\end{cor}

\begin{proof}
By Proposition \ref{prop:geodesic-direction}, the integral curves of the unit vector field $e_2$ are ambient geodesics, locally foliate $A$ and they are horizontal since $\langle e_2,\xi\rangle=\langle e_2,T+\nu N\rangle=0.$
\end{proof}

In order to prove our next result, we need to describe in more detail the coefficients $\gamma_k$ of the asymptotic expansion of the normal derivative of the Dirichlet temperature $u_D$. We have
$$
\frac{\partial u_D}{\partial N}(t,x)\sim \frac1{\sqrt{\pi t}}+\sum_{k\ge0}\gamma_k(x)\,t^{k/2},
$$
and each coefficient $\gamma_k$ can be written in terms of  differential operators as follows (see  \cite{bisterzo2025rigidity}):
\begin{equation*}
\gamma_k(x)=\left(1+\frac{k}{2}\right)D_{k+2}1(x), \ \  x\in\Sigma,
\end{equation*}
where $\{D_n\}_{n\in{\mathbb N}}$ are defined on $C^{\infty}(U)$ by a  recursive formula. For our purposes, we only need the explicit expressions of $\gamma_0$ and $\gamma_2$. 

We have that (see equation (4.2) in \cite{bisterzo2025rigidity})
\begin{equation}
D_2= \frac{1}{2}\mathcal N \ \mbox{ and } \  D_4= -\frac{1}{16}(\Delta\mathcal N+3\mathcal N\Delta),
\end{equation}
where $\mathcal N$ is the first order operator defined as
\begin{equation*}
\mathcal N \phi=2\langle\nabla\phi,\nabla\rho\rangle-\phi\Delta\rho, \ \ \phi\in C^{\infty}(U).
\end{equation*}
Then, 
$$
D_21=\frac{1}{2}\mathcal N1=-\frac{1}{2}\Delta\rho=\frac{1}{2}\mbox{div}(\nabla\rho)=\frac{1}{2}\mbox{div}(N)=-\frac{1}{2}\mbox{tr}(S)= -\frac{1}{2}\eta, \ \mbox{and}
$$
$$
D_41=-\frac{1}{16}(\Delta\mathcal N1+3\mathcal N\Delta1)=-\frac{1}{16}\Delta\mathcal N1=\frac{1}{16}\Delta\eta.
$$
Hence,
\begin{equation}
    \gamma_0=-\frac{1}{2}\eta \ \mbox{ and } \ \gamma_2=\frac18\Delta\eta.
\end{equation}

\begin{prop}
\label{prop:half-domain-necessary}
Let $\Omega\subset \E(\kappa,\tau)$ be a smooth $\frac12$-domain, where $\kappa-4\tau^2\neq0$. Then its boundary $\Sigma$ is minimal and satisfies $\langle ST,T\rangle=0.$
\end{prop}

\begin{proof}
By \cite[Lemma~4.1]{bisterzo2025rigidity}, the $\frac12$-property implies that the heat flow invariants of $\Omega_+$ and $\Omega_-$ coincide on $\Sigma$. Changing sides replaces $\rho$ by $-\rho$ and $\eta$ by $-\eta$, thus both $\gamma_0$ and $\gamma_2$ change sign. Consequently,
$$
\gamma_0=\gamma_2=0.
$$
The first identity implies $\eta|_\Sigma=0$, so $\Sigma$ is minimal.

With our positive-sign convention for the Laplacian, every smooth function $f$ on $U$ satisfies
$$
\Delta f=\overline{\Delta}f-f''+\eta f'.
$$
Since $\eta|_\Sigma=0$, its tangential Laplacian $\overline{\Delta}\eta$ also vanishes along
$\Sigma$. Hence,
$$
(\Delta\eta)\big|_\Sigma
=\bigl(\overline{\Delta}\eta-\eta''+\eta\eta'\bigr)\big|_\Sigma
=-\eta''\big|_\Sigma.
$$
Applying Proposition \ref{eta''}(ii), we obtain that 
along $\Sigma$ it holds
$$
0=\gamma_2
=-\frac18\eta''
=\frac14(\kappa-4\tau^2)\langle ST,T\rangle.
$$
Since $\kappa-4\tau^2\neq0$, the conclusion follows.
\end{proof}

\begin{cor}
\label{cor:half-domain-rulings}
Let $\Omega\subset \E(\kappa,\tau)$ be a smooth $\frac12$-domain, where $\kappa-4\tau^2\neq0$. Then every point of its boundary at which $T\neq0$ has a neighborhood ruled by horizontal ambient geodesics.
\end{cor}

\begin{proof}
Combine Proposition~\ref{prop:half-domain-necessary} with
Corollary~\ref{cor:horizontal-rulings}.
\end{proof}

\begin{rmk}
\label{T=0}
If $\tau\neq0$, there is no nonempty open subset $V\subset\Sigma$ on which $T\equiv0$. Indeed, since $T=\xi-\nu N$, this would imply $N=\pm E_3$ on $V$, and hence, in a local canonical frame,
$$ T_p\Sigma=\operatorname{span}\{E_1(p),E_2(p)\} \qquad\text{for every }p\in V. $$
Since $E_1$ and $E_2$ are tangent to $V$, their Lie bracket must also be tangent to $V$. However, $[E_1,E_2]=2\tau E_3$ is a nonzero normal vector field along $V$, a contradiction.

\noindent In the product spaces $\E(\kappa,0)=\mathbb M^2(\kappa)\times\mathbb R$, the condition $T\equiv0$ on $\Sigma$ implies that the height function is constant, since its tangential gradient is $T$ and $\Sigma$ is connected. Thus $\Sigma$ is contained in a horizontal slice $\mathbb M^2(\kappa)\times\{t_0\}$. As $\Sigma=\partial\Omega$ is a closed embedded surface, it is both open and closed in that slice, and therefore
$ \Sigma=\mathbb M^2(\kappa)\times\{t_0\}. $ Consequently, unless $\Sigma$ is a horizontal slice in a product space, the open set $A=\{p\in\Sigma:T(p)\neq0\}$ is nonempty.\end{rmk}

We can already conclude that the classification of $\frac12$-domains in the spaces $\E(\kappa,\tau)$, with $\kappa-4\tau^2\neq0$, is closely related to the classification of geodesically ruled minimal surfaces in these spaces, that is, the geodesically ruled minimal surfaces are the candidate surfaces to be the boundary of a $\frac12$-domain. A criterion to determine whether these surfaces indeed bound a $\frac12$-domain was given in \cite{bisterzo2025rigidity}:

\begin{teo}[Theorem 3.2 in \cite{bisterzo2025rigidity}]
\label{1/2 criterion}
Let $M$ be a stochastically complete Riemannian manifold and let
$\Omega_+\subset M$ be a smooth domain. Set
$\Omega_-:=M\setminus\overline{\Omega_+}$ and assume
$\Sigma:=\partial\Omega_+=\partial\Omega_-$.
Suppose that there exist a subgroup
$\mathcal T\leq\operatorname{Isom}(M)$ and an isometry
$\Psi\in\operatorname{Isom}(M)$ such that
\begin{enumerate}
\item $T(\Omega_\pm)=\Omega_\pm$ for every $T\in\mathcal T$;
\item $\Psi(\Omega_+)=\Omega_-$ and $\Psi(\Omega_-)=\Omega_+$;
\item for every $x\in\Sigma$, there is $T\in\mathcal T$
      such that $\Psi(x)=T(x)$.
\end{enumerate}
Then both $\Omega_+$ and $\Omega_-$ have the $\frac12$-property.
\end{teo}

Observe that Condition (2) implies $\Psi(\Sigma)=\Sigma$. Thus condition (3) is automatically satisfied when $\mathcal T$ acts transitively on $\Sigma$.

\section{Characterizing \texorpdfstring{$\frac{1}{2}$}{1/2}-Domains in the Heisenberg Space \texorpdfstring{$\Nil$}{Nil3}}
\label{sec:nil}

Up to homotheties and a choice of orientation, we may assume that $\Nil=\E(0,\frac12)$ is $\R^3$ endowed with the metric $g=dx^2+dy^2+\left(dz+\frac{1}{2}(ydx-xdy)\right)^2.$

For $\lambda\neq0,$ consider the helicoid
$$
\mathcal H_{\lambda}:=\{(x,y,z)\in \R^3 \colon \ x\sin(\lambda z)-y\cos(\lambda z)=0\},
$$
which admits the global parametrization
$$
X_{\lambda}(r,\theta)=\left(r\cos\theta,r\sin\theta, \frac{\theta}{\lambda}\right), \ (r,\theta)\in \R^2.
$$

The classification of geodesically ruled minimal surfaces in $\Nil$ was obtained in \cite{RuledHeisenberg}:

\begin{teo}[Theorem 2.3 in \cite{RuledHeisenberg}]
   Let $\Sigma$ be a connected minimal surface in $\Nil$ ruled by ambient geodesics. Then, up to an ambient isometry, $\Sigma$ is part of a vertical plane $\{y=0\}$, the horizontal umbrella $\{z=0\}$, a helicoid $\mathcal H_\lambda$ with $\lambda\ne0$, or the hyperbolic paraboloid $\left\{z=-\frac{xy}{2}\right\}.$
\label{ruled HEISENBERG}
\end{teo}

The model surfaces in Theorem~\ref{ruled HEISENBERG} are complete, connected and properly embedded, and each separates $\Nil$ into two connected components. The relation between the helicoids and the other three models as limiting surfaces is discussed in \cite{RuledHeisenberg}. We also recall that $\Nil$ admits
no totally geodesic surfaces \cite{Sanini1997, SouamToubiana2009}, in contrast to the space-form setting
considered in \cite{bisterzo2025rigidity}.

We can now characterize the $\frac12$-domains in $\Nil$.

\begin{teo}
Let $\Omega\subset \Nil$ be a smooth domain with nonempty, connected boundary $\Sigma=\partial\Omega$. Then $\Omega$ has the $\frac12$-property if, and only if, up to an ambient isometry, $\Sigma$ is a vertical plane, a horizontal umbrella, a helicoid $\mathcal H_\lambda$ with $\lambda\ne0$, or a hyperbolic paraboloid.
\end{teo}

\begin{proof}
Suppose that $\Omega$ has the $\frac12$-property. By Proposition \ref{prop:half-domain-necessary}, $\Sigma$ is minimal and satisfies $\langle ST, T\rangle=0.$ By Remark \ref{T=0}, we know that in any open subset of $\Sigma$, we can find a point where $T\neq0$ and, by Corollary \ref{cor:half-domain-rulings}, at any such point there is a neighborhood which is ruled by horizontal ambient geodesics. Then, by Theorem~\ref{ruled HEISENBERG} and the completeness of $\Sigma$ and of the model surfaces, we conclude that $\Sigma$ is congruent to one of these models.

The converse follows from Proposition~\ref{Heisenberg => 1/2 property} below.
\end{proof}

\begin{prop}\label{Heisenberg => 1/2 property}
Let $\Omega\subset\Nil$ be a smooth domain whose boundary is, up to an ambient isometry, one of the model surfaces in Theorem~\ref{ruled HEISENBERG}. Then $\Omega$ has the $\frac12$-property.  
\end{prop}

\begin{proof}
We will prove this result by considering each case separately. In each case, let $\Omega_+$ and $\Omega_-$ denote the two connected components of $\Nil\setminus\Sigma$, one of which is $\Omega$.

We use in the proof the following isometries in Nil$_3$: the left translations \[L_{(a,b,c)}(x,y,z) = \left(x+a,y+b,z+c+\frac{1}{2}(ay-bx)\right), \quad (a,b,c)\in\R^3,\] the rotations around the vertical axis
$$R_{\theta}(x,y,z)=(x\cos\theta-y\sin\theta,x\sin\theta+y\cos\theta,z), \quad \theta\in\R,$$ and the map $\Psi(x,y,z)=(x,-y,-z)$.

For each model, we verify that $\Psi$ interchanges $\Omega_+$ and $\Omega_-$, and construct a subgroup $\mathcal T\leq\operatorname{Isom(\Nil)}$ that preserves both components and satisfies $\Psi(p)\in\mathcal T\cdot p,
\ \text{for every }p\in\Sigma.$
The conclusion will then follow from Theorem~\ref{1/2 criterion}.

\begin{enumerate}
    \item[1)] Vertical plane $\Sigma=\{y=0\}$.
    
In this case, $\Omega_+=\{y>0\}$ and $\Omega_-=\{y<0\},$
so $\Psi$ interchanges the two components. Consider the subgroup of vertical translations $T_c(x,y,z)=(x,y,z+c), \ c\in\R.$ Each $T_c=L_{(0,0,c)}$ is an isometry preserving both components, and for any $p=(x_0,0,z_0)\in\Sigma$, we have $T_{-2z_0}(p) = (x_0,0,-z_0) = \Psi(p).$

\vspace{0.5cm}

    \item[2)] Horizontal umbrella $\Sigma=\{z=0\}$.
    
Here,
$\Omega_+=\{z>0\}$ and $\Omega_-=\{z<0\},$ so $\Psi$ interchanges the two components. Take $\mathcal T=\{R_\theta:\theta\in\R\}.$ Since each $R_\theta$ preserves the $z$-coordinate, it preserves both components. Given $p\in\Sigma$, choose $r\geq0$ and $\theta_0\in\R$ such that $p=(r\cos\theta_0,r\sin\theta_0,0).$
Then $R_{-2\theta_0}(p) = (r\cos\theta_0,-r\sin\theta_0,0) = \Psi(p).$

\vspace{0.5cm}

\item[3)] Helicoid $\Sigma=\mathcal H_\lambda$, with $\lambda\neq0$.

In this case, the two complementary domains are $\Omega_+ = \left\{(x,y,z)\in\R^3: x\sin(\lambda z)>y\cos(\lambda z) \right\}$
and $\Omega_- = \left\{(x,y,z)\in\R^3: x\sin(\lambda z)<y\cos(\lambda z)\right\}.$  Consider the subgroup of isometries formed by the screw motions $T_\alpha =  R_\alpha\circ L_{(0,0,\frac{\alpha}{\lambda})}$, for $\alpha\in \R$. Direct substitution into the inequalities defining the two domains gives
$T_\alpha(\Omega_\pm)=\Omega_\pm,$ and $\Psi(\Omega_\pm)=\Omega_\mp.$ Moreover, recall that $\Sigma$ is parametrized by $X_\lambda(r,\theta) =\left(r\cos\theta,\,r\sin\theta,\, \frac{\theta}{\lambda}\right).$ We can check that
$T_\alpha\bigl(X_\lambda(r,\theta)\bigr)=X_\lambda(r,\theta+\alpha),$ and $\Psi\bigl(X_\lambda(r,\theta)\bigr) = X_\lambda(r,-\theta).$ Then, for every $p=X_\lambda(r_0,\theta_0)\in\Sigma$, choosing $\alpha=-2\theta_0$ yields $T_{-2\theta_0}(p) = X_\lambda(r_0,-\theta_0) = \Psi(p).$

\vspace{0.5cm}

\item[4)] Hyperbolic paraboloid $\Sigma=\left\{z = -\frac{xy }{2}\right\}$.

Define $F(x,y,z)=z+\frac{xy}{2}.$ Then $\Omega_+=\{F>0\}$ and $ \Omega_-=\{F<0\}.$ Consider the subgroup of isometries generated by the left translations $T_b=L_{(0,b,0)},$ for $b\in \R.$ We have
$$
F\bigl(T_b(x,y,z)\bigr) = z-\frac{bx}{2}+\frac{x(y+b)}{2} = F(x,y,z),
$$
and
$$
F\bigl(\Psi(x,y,z)\bigr) = -z-\frac{xy}{2} = -F(x,y,z).
$$
Therefore, $T_b(\Omega_\pm)=\Omega_\pm,$ and $\Psi(\Omega_\pm)=\Omega_\mp.$
Finally, for $p=(x_0,y_0,z_0)\in\Sigma$, the identity $z_0=-x_0y_0/2$ gives $T_{-2y_0}(p) =(x_0,-y_0,z_0+x_0y_0)=(x_0,-y_0,-z_0) =\Psi(p).$

\end{enumerate} 

Thus, all the hypotheses of Theorem~\ref{1/2 criterion} hold in each case and, therefore, both complementary domains have the $\frac12$-property.
\end{proof}

\section{Characterizing \texorpdfstring{$\frac{1}{2}$}{1/2}-Domains in \texorpdfstring{$\mathbb{S}^2 \times \R$}{S² × R}}
\label{sec:s2xr}

Up to homotheties and a choice of orientation, we may assume that $\mathbb S^2\times\R=\E(1,0)$ is endowed with the product metric $g_{\mathbb S^2}+dw^2$, where $g_{\mathbb S^2}$ is the canonical constant curvature metric of the unit sphere. We write points in $\mathbb S^2\times\R$ as $(x,y,z,w)$, where $(x,y,z)\in \mathbb S^2$ and $w\in\R$ is the height coordinate.

For $a\neq0,$ consider the helicoid
$$
\mathcal H_a = \left\{ (x,y,z,w)\in \mathbb S^2\times\R: x\sin\left(\frac{w}{a}\right) = y\cos\left(\frac{w}{a}\right) \right\},
$$
which admits the global parameterization
$$
X_a(s,t) =\bigl(\cos t\cos s,\,\sin t\cos s,\,\sin s,\, at \bigr), \ (s,t)\in\R^2,\ a\in\R\setminus\{0\}.
$$

The geodesically ruled minimal surfaces of $\mathbb{S}^2\times \R$ were studied in \cite{Masaltsev2004} and \cite{RuledProducSpaces}. 

\begin{teo}[Theorem 3.4 in \cite{RuledProducSpaces}]
\label{ruled S^2 x R}
Let $\Sigma$ be a connected minimal surface in $\mathbb S^2\times\R$ ruled by ambient geodesics. Then, up to an ambient isometry, $\Sigma$ is part of a vertical cylinder $\gamma\times\R$ over a great circle $\gamma\subset \mathbb S^2$, a horizontal slice $\mathbb S^2\times\{w_0\}$, or a helicoid $\mathcal H_a, a\neq0$.
\end{teo}

The model surfaces presented in Theorem~\ref{ruled S^2 x R} are complete, connected and properly embedded, and each separates $\mathbb S^2\times\R$ into two connected components. Also, note that the horizontal slices and vertical cylinders over great circles are precisely the complete connected totally geodesic surfaces in $\mathbb S^2\times\R$ (see \cite[Corollary 3.5]{RuledProducSpaces}). We can now state the classification of $\frac12$-domains.

\begin{teo}
Let $\Omega\subset \mathbb S^2\times\R$ be a smooth domain with nonempty,
connected boundary $\Sigma=\partial\Omega$. Then $\Omega$ has the $\frac12$-property if, and only if, $\Sigma$ is totally geodesic or congruent to a helicoid $\mathcal H_a$ for some $a\neq0$.
\end{teo}
\begin{proof}
Suppose that $\Omega$ has the $\frac12$-property. By Proposition \ref{prop:half-domain-necessary}, $\Sigma$ is minimal and satisfies $\langle ST, T\rangle=0.$ If $T\equiv0$ on $\Sigma$, then by Remark~\ref{T=0}, $\Sigma$ is a horizontal slice. If $T\neq0$ at some point of $\Sigma,$ then 
by Corollary \ref{cor:half-domain-rulings}, at this point there is a neighborhood which is ruled by horizontal ambient geodesics. Therefore, by Theorem~\ref{ruled S^2 x R} and the completeness of $\Sigma$ and of the model surfaces, we conclude that $\Sigma$ is congruent to one of these models.

The converse follows from Proposition~\ref{S2 x R => 1/2 property} below.

\end{proof}

\begin{prop}\label{S2 x R => 1/2 property}
Let $\Omega\subset \mathbb S^2\times\R$ be a smooth domain whose boundary $\Sigma=\partial\Omega$ is, up to an ambient isometry, a horizontal slice, a vertical cylinder over a great circle, or a helicoid $\mathcal H_a$ with $a\neq0$. Then $\Omega$ has the $\frac12$-property.
\end{prop}

\begin{proof}
Let $\Omega_+$ and $\Omega_-$ denote the two connected components
of $(\mathbb S^2\times\R)\setminus\Sigma$, one of which is $\Omega$. We will prove the result by considering each case separately.

    \begin{enumerate}
        \item[1)] $\Sigma$ is totally geodesic.
        \
        
In both subcases below, we take the trivial subgroup
$\mathcal T=\{\operatorname{id}\}$ and construct an isometry $\Psi$ that interchanges the two components and fixes $\Sigma$ pointwise.

\medskip
\noindent
\textit{(1.a) Horizontal slice $\Sigma=\mathbb S^2\times\{w_0\}$.}

The two complementary domains are
$\Omega_+=\mathbb S^2\times(w_0,+\infty)$ and $\Omega_-=\mathbb S^2\times(-\infty,w_0).$
The reflection $\Psi(q,w)=(q,2w_0-w), \ q\in \mathbb S^2,\ w\in\R,$ is an isometry of the product metric which interchanges $\Omega_+$ and $\Omega_-$ and fixes every point of $\Sigma$.

\medskip

\noindent
\textit{(1.b) Vertical cylinder $\Sigma=\gamma\times\R$.}

Let $H_+$ and $H_-$ be the two open hemispheres bounded by the
great circle $\gamma$. Then
$\Omega_+=H_+\times\R$ and $\Omega_-=H_-\times\R.$
Let $\sigma_\gamma: \mathbb S^2\to \mathbb S^2$ be the reflection across $\gamma$.
The product isometry $\Psi(q,w)=(\sigma_\gamma(q),w)$
interchanges the two complementary domains and fixes $\Sigma$ pointwise.

\medskip

Thus, in both subcases, all the hypotheses of Theorem~\ref{1/2 criterion} hold with $\mathcal T=\{\operatorname{id}\}$.

\medskip

        \item[2)] $\Sigma$ is a helicoid $\mathcal H_a$, with $a\ne0.$
        
Its two complementary domains are $
\Omega_+ = \left\{ (x,y,z,w)\in \mathbb S^2\times\R: x\sin\left(\frac{w}{a}\right) > y\cos\left(\frac{w}{a}\right) \right\}$
and $ \Omega_- = \left\{ (x,y,z,w)\in \mathbb S^2\times\R: x\sin\left(\frac{w}{a}\right) < y\cos\left(\frac{w}{a}\right) \right\}.$
 Consider the subgroup of isometries generated by the screw motions $T_\theta(x,y,z,w) = \bigl( x\cos\theta-y\sin\theta,\, x\sin\theta+y\cos\theta,\, z,\, w+a\theta \bigr).$
Each $T_\theta$ is the composition of a rotation of $\mathbb S^2$ around the $z$-axis and a vertical translation, and hence is an isometry. We also consider the isometry
$\Psi(x,y,z,w)=(x,-y,z,-w).$
Direct substitution into the inequalities defining the two
domains gives $T_\theta(\Omega_\pm)=\Omega_\pm,$ and $\Psi(\Omega_\pm)=\Omega_\mp.$ Moreover, recall that $\Sigma$ is parametrized by $X_a(s,t) =\bigl(\cos t\cos s,\,\sin t\cos s,\,\sin s,\, at \bigr)$. We can check that  $T_\theta\bigl(X_a(s,t)\bigr)=X_a(s,t+\theta),$ and $\Psi\bigl(X_a(s,t)\bigr)=X_a(s,-t).$
Hence, for every $p=X_a(s_0,t_0)\in\Sigma$, choosing $\theta=-2t_0$ yields $T_{-2t_0}(p) = X_a(s_0,-t_0) = \Psi(p).$

Therefore, all the hypotheses of Theorem~\ref{1/2 criterion} hold in the case of the helicoid as well, and we conclude that both complementary domains have the $\frac12$-property.
    \end{enumerate}
\end{proof}

\section{Characterizing \texorpdfstring{$\frac{1}{2}$}{1/2}-Domains in \texorpdfstring{$\mathbb{H}^2 \times \R$}{H² × R}}
\label{sec:h2xr}

Up to homotheties and a choice of orientation, we may assume that $\hr=\E(-1,0)$. In this section, we use the unit disk model $\mathbb{D} = \left\{(x,y)\in\R^2:x^2+y^2<1\right\}$
of $\mathbb{H}^2$. Thus $\mathbb{H}^2\times\R$ is identified with $\mathbb{D}\times\R$, equipped with the product metric
$g=\frac{4(dx^2+dy^2)}{(1-x^2-y^2)^2}+dz^2.$

The geodesically ruled minimal surfaces in $\mathbb{H}^2\times\R$
were studied in \cite{ RuledProducSpaces,Masaltsev2004}. 

\begin{teo}[Theorem 4.4 in \cite{RuledProducSpaces}]
\label{ruled H^2 x R}
Let $\Sigma$ be a connected minimal surface in $\mathbb{H}^2\times\R$ ruled by ambient geodesics. Then, up to an ambient isometry, $\Sigma$ is part of a vertical plane $\gamma\times\R$ over a complete geodesic $\gamma\subset\mathbb{H}^2$, a horizontal slice $\mathbb{H}^2\times\{z_0\}$, or a helicoidal surface of elliptic, parabolic, or hyperbolic type.
\end{teo}

Representatives of the three helicoidal families can be written in disk coordinates as follows. These expressions are obtained from the parametrizations in \cite[Remark 4.6]{RuledProducSpaces}. In each case, $a\in\R\setminus\{0\}$.

\begin{itemize}
    \item Elliptic helicoid: $X_E^a(r,s)=(r\cos s,r\sin s,as), \ (r,s)\in(-1,1)\times\R.$
    \item Parabolic helicoid: $X_P^a(u,v)=\left(u,v,\frac{av}{(1-u)^2+v^2}\right), \ (u,v)\in\mathbb{D}.$
    \item Hyperbolic helicoid:
$X_H^a(u,v) = \left(u,v, a\log\frac{(1+u)^2+v^2}{(1-u)^2+v^2}\right), \ (u,v)\in\mathbb{D}.$
\end{itemize}
We denote their images by $\mathcal H_E^a$, $\mathcal H_P^a$ and
$\mathcal H_H^a$, respectively. 

All the model surfaces in Theorem~\ref{ruled H^2 x R} are connected and properly embedded, and each separates $\mathbb{H}^2\times\R$ into two connected components. The horizontal slices and vertical planes are precisely the complete connected totally geodesic surfaces in $\mathbb{H}^2\times\R$ (see \cite[Corollary 4.5]{RuledProducSpaces}). We can now state the classification of $\frac12$-domains.

\begin{teo}
Let $\Omega\subset\mathbb{H}^2\times\R$ be a smooth domain with nonempty, connected boundary $\Sigma=\partial\Omega$. Then $\Omega$ has the $\frac12$-property if, and only if, $\Sigma$ is totally geodesic or congruent to one of the helicoids $\mathcal H_E^a$, $\mathcal H_P^a$, or $\mathcal H_H^a$, for some
$a\neq0$.
\end{teo}

\begin{proof}
Suppose that $\Omega$ has the $\frac12$-property. By Proposition \ref{prop:half-domain-necessary}, $\Sigma$ is minimal and satisfies $\langle ST, T\rangle=0.$ If $T\equiv0$ on $\Sigma$, then by Remark~\ref{T=0}, $\Sigma$ is a horizontal slice. If $T\neq0$ at some point of $\Sigma,$ then 
by Corollary \ref{cor:half-domain-rulings}, at this point there is a neighborhood which is ruled by horizontal ambient geodesics. Therefore, by Theorem~\ref{ruled H^2 x R} and the completeness of $\Sigma$ and of the model surfaces, we conclude that $\Sigma$ is congruent to one of these models.

The converse follows from Proposition~\ref{H2 x R => 1/2 property} below.
\end{proof}

\begin{prop}\label{H2 x R => 1/2 property}
Let $\Omega\subset\mathbb{H}^2\times\R$ be a smooth domain whose boundary $\Sigma=\partial\Omega$ is, up to an ambient isometry, a horizontal slice, a vertical plane over a complete geodesic, or one of the helicoids $\mathcal H_E^a$, $\mathcal H_P^a$, or $\mathcal H_H^a$, with $a\ne0$. Then $\Omega$ has the $\frac12$-property.
\end{prop}

\begin{proof}
Let $\Omega_+$ and $\Omega_-$ denote the two connected components of $(\mathbb{H}^2\times\R)\setminus\Sigma$, one of which is $\Omega$. In each case, we need to show that the hypotheses of Theorem~\ref{1/2 criterion} are satisfied.
 
    \begin{enumerate}
        \item[Case 1:] $\Sigma$ is totally geodesic.
        
If $\Sigma=\mathbb{H}^2\times\{z_0\}$, the reflection  $\Psi(q,z)=(q,2z_0-z)$ is an isometry of $\hr$ interchanging the two complementary domains and fixing $\Sigma$ pointwise.

If $\Sigma=\gamma\times\R$, consider $\sigma_\gamma:\mathbb{H}^2\to\mathbb{H}^2$ the reflection across the complete geodesic $\gamma$. Then the isometry $\Psi(q,z)=(\sigma_\gamma(q),z)$ also interchanges the complementary domains and fixes $\Sigma$ pointwise. 

Therefore, by considering the trivial subgroup of isometries $\mathcal T=\{\operatorname{id}\}$, the conclusion follows from Theorem \ref{1/2 criterion}.

\vspace{0.3cm}

        \item[Case 2:] $\Sigma$ is a helicoidal surface. We will consider the three types separately.
        \begin{enumerate}
            \item[(2a)] Elliptic helicoid $\Sigma=\mathcal H_E^a$.
            
The two complementary domains are
$\Omega_+ = \left\{ (x,y,z)\in\mathbb{D}\times\R: x\sin\frac{z}{a}>y\cos\frac{z}{a}\right\}
$
and
$
\Omega_-=\left\{(x,y,z)\in\mathbb{D}\times\R: x\sin\frac{z}{a}<y\cos\frac{z}{a} \right\}.
$
Consider the subgroup of isometries generated by the screw motions
$T_c(x,y,z) = (x\cos c-y\sin c,\ x\sin c+y\cos c,\ z+ac).$ Each $T_c$ is the composition of a rotation of the disk and a vertical translation, and hence is an isometry. We also consider the isometry $\Psi(x,y,z)=(x,-y,-z).$ We can check directly that each screw motion $T_c$ preserves both $\Omega^+$ and $\Omega^-$, while $\Psi$ reverses them. Moreover,
$T_c\bigl(X_E^a(r,s)\bigr)=X_E^a(r,s+c), \mbox{ and }\Psi\bigl(X_E^a(r,s)\bigr)=X_E^a(r,-s).$
Thus, for every $p=X_E^a(r_0,s_0)\in\Sigma$, choosing $c=-2s_0$ yields $T_{-2s_0}(p)=X_E^a(r_0,-s_0)=\Psi(p).$
Therefore, the hypotheses of Theorem \ref{1/2 criterion} hold.

\medskip

\item[(2b)] Parabolic helicoid $\Sigma=\mathcal H_P^a$.

For each $s\in\R$, let $\gamma_s=\Sigma\cap\bigl(\mathbb H^2\times\{s\}\bigr)$ and $\ell_s=\pi(\gamma_s),$
where $\pi:\mathbb H^2\times\R\to\mathbb H^2$ is the vertical projection. The geodesics $\ell_s$ share the ideal endpoint $\zeta=(1,0)$, and $\ell_0=\{y=0\}.$

Given $c\in \R$, let $P_c$ be the parabolic translation fixing $\zeta$ sending $\ell_s$ to $\ell_{s+c}$, and let $T_c$ be the composition of $P_c$ with vertical translation by $c$. Then $T_c(\gamma_s)=\gamma_{s+c},$ and $T_c(\Omega_\pm)=\Omega_\pm.$ Consider the isometry $\Psi(x,y,z)=(x,-y,-z)$ which is the
composition of reflection across $\ell_0\times\R$ with reflection
across $\mathbb H^2\times\{0\}$.  Consequently, $\Psi(\gamma_s)=\gamma_{-s},$ and $\Psi(\Sigma)=\Sigma.$ Moreover, $\Psi$ fixes $\gamma_0$ pointwise and reverses the plane orthogonal to $\gamma_0$ at each of its points. In particular, it reverses the normal to $\Sigma$ along $\gamma_0$. Hence, $\Psi(\Omega_\pm)=\Omega_\mp.$ Finally, given $p\in\gamma_s$, we have that $\Psi(p)=T_{-2s}(p).$ Therefore, the hypotheses of Theorem \ref{1/2 criterion} are satisfied.

\medskip

\item[(2c)] Hyperbolic helicoid $\Sigma=\mathcal H_H^a$.

For each $s\in\R$, let $\gamma_s=\Sigma\cap\bigl(\mathbb H^2\times\{s\}\bigr)$ and $\ell_s=\pi(\gamma_s).$  In particular, in this case, $\ell_0=\{x=0\}$. Given $c\in \R,$ let $H_c$ be the hyperbolic translation along the geodesic $\{y=0\}$ so that $ H_c(\ell_s)=\ell_{s+c},$ and let $T_c$ be the composition of $H_c$ with vertical translation by $c$. Then,  $T_c(\gamma_s)=\gamma_{s+c}$ and $T_c(\Omega_\pm)=\Omega_\pm.$ Consider the isometry $\Psi(x,y,z)=(-x,y,-z)$ which is the composition of reflection across $\ell_0\times\R$ with reflection across $\mathbb H^2\times\{0\}$. Then $\Psi(\gamma_s)=\gamma_{-s}.$ Moreover, $\Psi$ preserves $\Sigma$, fixes $\gamma_0$ pointwise, and reverses the normal to $\Sigma$ along $\gamma_0$. Thus, $\Psi(\Omega_\pm)=\Omega_\mp.$ Finally, given $p\in\gamma_s$, we have that $\Psi(p)=T_{-2s}(p).$ Therefore, the hypotheses of Theorem \ref{1/2 criterion} hold. 
\end{enumerate}

\end{enumerate}

In every case, both complementary domains have the $\frac12$-property, and the proposition follows.
\end{proof}

\section{Characterizing \texorpdfstring{$\frac{1}{2}$}{1/2}-Domains in the Berger Spheres}
\label{sec:berger}

In this section we only consider non-round Berger spheres. After a homothety, we identify the ambient manifold with
$\mathbb S^3=\left\{(z_1,z_2)\in\mathbb C^2:|z_1|^2+|z_2|^2=1\right\}$ and use the Hopf vector field
$\xi(z_1,z_2)=(iz_1,-iz_2).$
Writing $\langle\cdot,\cdot\rangle_0$ for the round metric, the Berger metric is given by
$$
g_\delta(v,w) = \delta^2\langle v,w\rangle_0 +(1-\delta^2)\langle v,\xi\rangle_0\langle w,\xi\rangle_0, \ \delta>0,\ \delta\ne1.
$$
Thus $\xi$ is unit, while horizontal lengths are multiplied by $\delta$. An isometry $\phi$ of the round metric is also an isometry of $g_\delta$ whenever $d\phi_p(\xi_p)=\pm\xi_{\phi(p)}$
with a fixed choice of sign. In particular, the diagonal maps
$$
D_{\theta_1,\theta_2}(z_1,z_2) = (e^{i\theta_1}z_1,e^{i\theta_2}z_2),
$$
which rotate the two complex coordinates independently,  preserve the round metric and the Hopf vector field $\xi$, and therefore are isometries of the Berger metric.

It is known that non-round Berger spheres admit no totally geodesic surfaces \cite[Theorem 1]{SouamToubiana2009}. Moreover, Remark \ref{T=0} implies that $T$ cannot vanish on a nonempty open subset of a surface. 

The classification of ruled minimal surfaces was obtained in \cite{RuledBerger}.

\begin{teo}[\cite{RuledBerger}]
\label{ruled BERGER}
Let $\Sigma$ be a connected minimal surface in a non-round Berger sphere, ruled by ambient geodesics. Then, up to an ambient isometry, $\Sigma$ is locally a regular piece of a surface parametrized by
$$
X_\alpha(s,t) = \bigl(e^{i\alpha s}\cos t,\,e^{is}\sin t\bigr), \qquad (s,t)\in\R^2,\quad \alpha\in\R.
$$
Conversely, these parametrizations give ruled minimal surfaces wherever they are regular. 
\end{teo}

We can easily see that $X_\alpha(s,t)=T_s^\alpha(\gamma(t))$, where $\gamma(t)=(\cos t,\sin t)$ is the real horizontal great circle and $T_c^\alpha(z_1,z_2) = \bigl(e^{i\alpha c}z_1,\,e^{ic}z_2\bigr), \ c\in\R,$ form a one-parameter group of Berger isometries. 

Let us denote the image of $X_\alpha$ by $\Sigma_\alpha$. Since we want $\Sigma_\alpha$ to be the boundary of a smooth domain, we need to determine for which $\alpha$ the surface $\Sigma_\alpha$ is embedded.

We know that at any point in $\Sigma_\alpha$ with two parameter representations, the corresponding tangent planes must agree in order for $\Sigma_\alpha$ to be embedded. Suppose $\alpha\ne0$. Notice that at $p=(0,1)$, we have $X_\alpha\left(0,\frac\pi2\right) = X_\alpha\left(\pi,-\frac\pi2\right) =p,$ and the two tangent planes are
$\operatorname{span}_{\R}\{(0,i),(1,0)\},$ and $\operatorname{span}_{\R}\{(0,i),(e^{i\pi\alpha},0)\}.$
Hence, they agree only if $e^{i\pi\alpha}\in\R$, that is, $\alpha\in\mathbb Z$. Similarly, at $q=(1,0)$,
$X_\alpha(0,0) = X_\alpha\left(\frac\pi\alpha,\pi\right) =q,$
and the corresponding tangent planes are $\operatorname{span}_{\R}\{(i,0),(0,1)\}$ and $\operatorname{span}_{\R}\{(i,0),(0,e^{i\pi/\alpha})\}.$
Hence, their equality requires $1/\alpha\in\mathbb Z$. Consequently, we conclude that $\alpha=1$ or $\alpha=-1$.

Conversely, all three images with $\alpha\in\{-1,0,1\}$ are smooth, connected, compact embedded surfaces. In fact, they are given by
$$
\begin{aligned}
\Sigma_0 &=\{(z_1,z_2)\in \mathbb S^3:\operatorname{Im}z_1=0\},\\
\Sigma_1 &=\{(z_1,z_2)\in \mathbb S^3:\operatorname{Im}(z_1\overline{z_2})=0\},\\
\Sigma_{-1} &=\{(z_1,z_2)\in \mathbb S^3:\operatorname{Im}(z_1z_2)=0\}.
\end{aligned}
$$
The first is the equatorial two-sphere as a subset of the underlying round sphere (which is not totally geodesic for $g_\delta$). To see the topology of $\Sigma_1$, consider the diffeomorphism
$U(z_1,z_2) = \frac1{\sqrt2}\bigl(z_1+iz_2,\,z_1-iz_2\bigr).$
It satisfies $U\bigl(X_1(s,t)\bigr) = \frac1{\sqrt2}\bigl(e^{i(s+t)},\,e^{i(s-t)}\bigr),$
and hence sends $\Sigma_1$ onto the product torus $\{|w_1|=|w_2|=1/\sqrt2\}\subset \mathbb S^3$. While the diffeomorphism $(z_1,z_2)\mapsto(\overline{z_1},z_2)$ sends $\Sigma_{-1}$ onto $\Sigma_1$. 

In particular, each of the three models separates $\mathbb S^3$ into exactly two connected components. For $\Sigma_0$ the components are open balls, and for $\Sigma_1$ and $\Sigma_{-1}$ they are interiors of solid tori. Moreover,  all three surfaces are complete with their induced Berger metrics.

We can now characterize the $\frac12$-domains.

\begin{teo}
Let $\Omega$ be a smooth domain in a non-round Berger sphere with nonempty, connected boundary $\Sigma=\partial\Omega$. Then $\Omega$ has the $\frac12$-property if, and only if, up to an ambient isometry,
$$
\Sigma=\Sigma_\alpha \text{ for some }\alpha\in\{-1,0,1\}.
$$
\end{teo}

\begin{proof}
Suppose that $\Omega$ has the $\frac12$-property. By Proposition \ref{prop:half-domain-necessary}, $\Sigma$ is minimal and satisfies $\langle ST, T\rangle=0.$ By Remark \ref{T=0}, we know that at any open subset of $\Sigma$, we can find a point where $T\neq0$ and, by Corollary \ref{cor:half-domain-rulings}, at any such a point there is a neighborhood which is ruled by horizontal ambient geodesics. Hence, by Theorem~\ref{ruled BERGER} and the completeness of $\Sigma$ and of the model surfaces, we conclude that, after an ambient isometry, $\Sigma$ is congruent to one of these models. Since $\Sigma$ is embedded, we have $\alpha\in\{-1,0,1\}$. 

The converse follows from Proposition~\ref{Berger => 1/2 property} below.

\end{proof}

\begin{prop}
\label{Berger => 1/2 property}
Let $\Omega$ be a smooth domain in a non-round Berger sphere whose boundary is, up to an ambient isometry, one of the surfaces
 $\Sigma_\alpha$ with $\alpha\in\{-1,0,1\}$. Then $\Omega$ has the $\frac12$-property.
\end{prop}

\begin{proof}
We use the same geometric argument for all three surfaces. Let $\Omega_+$ and $\Omega_-$ be the two connected components of $\mathbb S^3\setminus\Sigma_\alpha$, one of which is $\Omega$. The isometry $\Psi(z_1,z_2)=(\overline{z_1},\overline{z_2})$ fixes the real horizontal great circle $\gamma$ pointwise and is the rotation by $\pi$ about $\gamma$ (in fact, along $\gamma$, its differential fixes the tangent line  and acts as minus the identity on its orthogonal complement). Consider the subgroup of isometries generated by $T_c^\alpha(z_1,z_2) = \bigl(e^{i\alpha c}z_1,\,e^{ic}z_2\bigr), \ c\in\R.$ We can check that
$T_c^\alpha\bigl(X_\alpha(s,t)\bigr)=X_\alpha(s+c,t),$ and $
\Psi\bigl(X_\alpha(s,t)\bigr)=X_\alpha(-s,t)$ which shows that both $\mathcal T_\alpha$ and $\Psi$ preserve $\Sigma_\alpha$. 

Observe that $T_c^\alpha$ preserves both connected components. In fact, we know that any diffeomorphism that preserves the boundary of the two connected components will either preserve both components or exchange them, since $T_c^\alpha= T_{c/2}^\alpha \circ T_{c/2}^\alpha$, we conclude that it preserves both components. On the other hand, since $\Psi$ reverses the normal to $\Sigma_\alpha$ along $\gamma$, it exchanges the local sides of the surface there, and hence interchanges the two connected complementary components globally.

Finally, for any $p=X_\alpha(s,t)\in\Sigma_\alpha$,
$\Psi(p)=X_\alpha(-s,t)=T_{-2s}^\alpha(p).$
Therefore, the hypotheses of Theorem \ref{1/2 criterion} are satisfied and, consequently, both complementary domains have the $\frac12$-property.
\end{proof}

\section{Characterizing \texorpdfstring{$\frac{1}{2}$}{1/2}-Domains in \texorpdfstring{$\widetilde{PSL}_2(\R)$}{PSL(2,R)}}
\label{sec:psl}

Up to a homothety, we can assume that $\widetilde{PSL}_2(\R)=\E(-1,\tau), \tau\neq 0.$ We can consider two models for $\widetilde{PSL}_2(\R)$ depending on the chosen model for the hyperbolic plane $\hh$. In the half-plane model we have
$$\widetilde{PSL}_2(\R)=\{(x,y,z)\in\mathbb R^3:y>0\},\
g=\frac{dx^2+dy^2}{y^2}+ \left(dz+2\tau\frac{dx}{y}\right)^2,$$
and in the disk model, we have
$$
\widetilde{PSL}_2(\R)=\mathbb D\times\mathbb R,\
g=\frac{4(du^2+dv^2)}{(1-u^2-v^2)^2}+\left(dw+\frac{4\tau(v\,du-u\,dv)}{1-u^2-v^2}\right)^2.$$

To avoid confusion, throughout this section, we will use the coordinates $(x, y, z)$ when considering the half-plane model, and the coordinates $(u, v, w)$, when considering the disk model.

The classification of ruled minimal surfaces in $\widetilde{PSL}_2(\R)$ was obtained in \cite{PSL}, where they  used a different approach to describe them. We describe below the corresponding model surfaces using our notation.

\begin{teo}[\cite{PSL}]
Let $\Sigma$ be a connected minimal surface in $\widetilde{PSL}_2(\R)$ ruled by ambient geodesics. Then, up to an ambient isometry, $\Sigma$ is part of one of the following models:
\begin{enumerate}
\item the vertical plane $\Sigma_V=\{x=0\};$
\item a parabolic model $\Sigma_P^a=\{z=ax\},\ a\in\mathbb R;$
\item a hyperbolic model, parametrized in the upper half-plane model by
$$
X_H^a(s,t)=\left(e^s\tanh t,e^s\operatorname{sech}t, as-2\tau\arcsin(\tanh t)\right), \ (s,t)\in\mathbb R^2, \ a\in\mathbb R;
$$
\item an elliptic model, parametrized in the disk model by
$$
X_E^a(s,t)=\left(\tanh\frac t2\cos s, \tanh\frac t2\sin s,as\right), \ (s,t)\in\mathbb R^2, \ a\in\mathbb R.
$$
\end{enumerate}
    \label{ruled PSL}
\end{teo}

Observe that all surfaces in Theorem \ref{ruled PSL} are connected, properly embedded and complete, and each separates  $\widetilde{PSL}_2(\R)$ into two connected components. In fact, this can be immediately seen in the cases of the vertical plane, and of the parabolic model. Let us check that this is indeed true in the cases of the hyperbolic and elliptic models.

In fact, the hyperbolic models are entire graphs. To see this, denote by $\Sigma_H^a$ the image of $X_H^a$, and set
$$
F_H^a(x,y,z)=z-a\log\sqrt{x^2+y^2}+2\tau\arctan\frac{x}{y}.
$$
On $\Sigma_H^a$, we have $\sqrt{x^2+y^2}=e^s$ and $\arctan\frac{x}{y}=\arctan(\sinh t)=\arcsin(\tanh t),$ hence, $F_H^a(X_H^a(s,t))=0$. Conversely, if $F_H^a(x,y,z)=0$, we can take $s=\log\sqrt{x^2+y^2}$ and $t=\operatorname{arcsinh}\frac{x}{y}.$
Then
$$
\tanh t=\frac{x}{\sqrt{x^2+y^2}}, \  \operatorname{sech}t=\frac{y}{\sqrt{x^2+y^2}}, \ \mbox{and } \arcsin(\tanh t)=\arctan\frac{x}{y},
$$
which proves that $(x,y,z)=X_H^a(s,t)$. Hence, we have proved that
$$\Sigma_H^a=(F_H^a)^{-1}(0)=\left\{(x,y,z)\in \widetilde{PSL}_2(\R);\  z= f_H^a(x,y)\right\},$$
where $$ f_H^a(x,y)=a \log\sqrt{x^2+y^2} -2\tau \arctan\frac{x}{y}.$$

The map $\psi(x,y,z)=(x,y, z-f_H^a(x,y))$ is a global diffeomorphism that satisfies $\psi(\Sigma_H^a)=\hh\times\{0\}$. Therefore, $\Sigma_H^a$ is a complete, embedded surface that separates the ambient space into two connected components. 

For the elliptic family, let us denote by $\Sigma_E^a$ the image of $X_E^a$. Observe that when $a=0$, $\Sigma_E^0$ is the umbrella $\mathbb D\times\{0\}$ which is a vertical graph, and it clearly separates the ambient space into two connected components. Now suppose that $a\neq0$ and define
$$
F_E^a(u,v,w)=u\sin\frac wa-v\cos\frac wa.
$$

We can easily see that $F_E^a(X_E^a(s,t))=0.$ Conversely, if $F_E^a(u,v,w)=0$, we can take $s=\frac{w}{a}, r=u\cos s+v\sin s$ and $t=2\operatorname{arctanh}(r).$ Then,
$$
(u, v)=r(\cos s, \sin s)=(\tanh\frac t2\cos s, \tanh\frac t2\sin s),
$$
with $-1<r<1,$ which proves that $(u,v,w)=X_E^a(s,t).$ Hence, in the disk model
$$
\Sigma_E^a=\{X_E^a(s,t); (s,t)\in\R^2\}=(F_E^a)^{-1}(0)=\left\{(u,v,w)\in \widetilde{PSL}_2(\R);\ u\sin\frac wa-v\cos\frac wa=0  \right\}.
$$

The map $\psi(u,v,w)=\left(u\cos\frac wa+v\sin\frac wa,
-u\sin\frac wa+v\cos\frac wa,w\right)$ is a global diffeomorphism in $\mathbb D\times \R$ that satisfies $\psi(\Sigma_E^a)=\{(u,v, w)\in \mathbb{D}\times \R; v=0\}$. Therefore, for $a\neq0$, $\Sigma_E^a$ is a complete, embedded surface that separates the ambient space into two connected components. 

We can now state the characterization of $\frac12$-domains.

\begin{teo}
Let $\Omega\subset \E(-1,\tau)=\widetilde{PSL}_2(\R), \tau\neq0,$ be a smooth domain with nonempty, connected boundary $\Sigma=\partial\Omega$. Then $\Omega$ has the $\frac12$-property if, and only if, up to an ambient isometry, $\Sigma$ is one of the models in Theorem \ref{ruled PSL}.
\end{teo}

\begin{proof}
Suppose that $\Omega$ has the $\frac12$-property. By Proposition \ref{prop:half-domain-necessary}, $\Sigma$ is minimal and satisfies $\langle ST, T\rangle=0.$ By Remark \ref{T=0}, we know that at any open subset of $\Sigma$, we can find a point where $T\neq0$ and, by Corollary \ref{cor:half-domain-rulings}, at any such a point there is a neighborhood which is ruled by horizontal ambient geodesics. Then, by Theorem~\ref{ruled PSL} and the completeness of $\Sigma$ and of the model surfaces, we conclude that $\Sigma$ is congruent to one of these models.

The converse follows from Proposition~\ref{PSL => 1/2 property} below.
\end{proof}

\begin{prop}
    \label{PSL => 1/2 property}
Let $\Omega\subset \widetilde{PSL}_2(\R)$ be a smooth domain whose boundary $\Sigma=\partial\Omega$ is, up to an ambient isometry, the vertical plane $\{x=0\}$, a parabolic model $\{z=ax\},$ a hyperbolic model $\Sigma_H^a$, or an elliptic model $\Sigma_E^a$, with $a\in \R$. Then $\Omega$ has the $\frac12$-property.
\end{prop}

\begin{proof}
    We need to verify the hypotheses of Theorem \ref{1/2 criterion} for each of these surfaces. In every case, we will denote by $\Omega^+$ and $\Omega^-$ the two connected components of $\widetilde{PSL}_2(\R)\setminus \Sigma$.

\begin{enumerate}
    \item[Case 1:] {\it Vertical plane $\Sigma=\{x=0\}.$}
    
\noindent Consider the vertical translations $T_c(x, y, z)=(x,y,z+c)$, $c\in\R$, and the isometry $\Psi(x,y,z)=(-x,y,-z)$. We can check that each $T_c$ preserves both $\Omega^+$ and $\Omega^-$, while $\Psi$ reverses them. Moreover, given $p\in\Sigma,$ we have $p=(0,y,z)$ for some $y,z\in \R,$ and we can see that $T_{-2z}(p)=\Psi(p).$ Therefore, the hypotheses of Theorem \ref{1/2 criterion} hold.

\vspace{0.3cm}

    \item[Case 2:] {\it Parabolic model $\Sigma=\{z=ax\}.$}

\noindent Consider the one-parameter group of isometries $T_c(x,y,z)=(x+c,y,z+ac), c \in \R$, and the isometry $\Psi(x,y,z)=(-x,y,-z)$. We can check that each $T_c$ preserves both $\Omega^+$ and $\Omega^-$, while $\Psi$ reverses them. Moreover, given $p\in\Sigma,$ we have $p=(x,y,ax)$ for some $x,y\in \R,$ and we can see that $T_{-2x}(p)=\Psi(p).$ Therefore, the hypotheses of Theorem \ref{1/2 criterion} hold. 

\vspace{0.3cm}

\item[Case 3:] {\it Hyperbolic model}

\noindent In this case, the surface $\Sigma=\Sigma^a_H$ is parametrized in the half-plane model by  $$X_H^a(s,t)=\left(e^s\tanh t,e^s\operatorname{sech}t, as-2\tau\arcsin(\tanh t)\right), \ (s,t)\in\mathbb R^2, \ a\in\mathbb R,$$ and $\Sigma_H^a= (F_H^a)^{-1}(0),$ where $F_H^a(x,y,z)=z-a\log\sqrt{x^2+y^2}+2\tau\arctan\frac{x}{y}.$ Hence, $\Omega^+=\{F_H^a>0\}$ and $\Omega^-=\{F_H^a<0\}.$ Consider the one-parameter group of isometries defined in the half-plane model by $T_c(x,y,z)=(e^cx, e^cy, z+ac), c\in\R$, and take the isometry $\Psi(x,y,z)=\left(\frac{x}{x^2+y^2}, \frac{y}{x^2+y^2}, -z-4\tau\arctan\frac{x}{y}\right)$. We can check that each $T_c$ preserves both $\Omega^+$ and $\Omega^-$, while $\Psi$ reverses them. Moreover, given $p\in\Sigma_H^a,$ we have $p=X_H^a(s,t)$ for some $s,t\in\R$, then taking $c=-2s$, we obtain $T_{-2s}(p)=\Psi(p).$ Therefore, the hypotheses of Theorem \ref{1/2 criterion} are satisfied. 

\medskip

\item[Case 4:] {\it Elliptic model}

\noindent In this case, the surface $\Sigma=\Sigma^a_E$ is parametrized in the disk model by 
$$
X_E^a(s,t)=\left(\tanh\frac t2\cos s, \tanh\frac t2\sin s,as\right), \ (s,t)\in\mathbb R^2, \ a\in\mathbb R,
$$
and, for $a\neq 0,$ we have $\Sigma_E^a=(F_E^a)^{-1}(0),$ where $F_E^a(u,v,w)=u\sin\frac wa-v\cos\frac wa.$ Hence, for $a\neq0,$ we have
$\Omega^+=\{F_E^a>0\}$ and $\Omega^-=\{F_E^a<0\}.$ Consider the one-parameter group of isometries defined in the disk model by 
$T_\theta(u,v,w) = (u\cos\theta - v \sin\theta, u\sin\theta + v \cos\theta, w+a\theta), \theta\in\R$, and take the isometry $\Psi(u,v,w)=(u,-v,-w).$  We can check that each $T_{\theta}$ preserves both $\Omega^+$ and $\Omega^-$, while $\Psi$ reverses them. Moreover, given $p\in\Sigma_E^a,$ we have $p=X_E^a(s,t)$ for some $s,t\in\R$, then, taking $\theta=-2s,$ we obtain $T_{-2s}(p)=\Psi(p).$ Therefore, the hypotheses of Theorem \ref{1/2 criterion} are satisfied. 

Notice that when $a=0$, $\Sigma=\Sigma_E^0=D\times\{0\}$ is the horizontal umbrella in the disk model, with $\Omega^+=\{w>0\}$ and $\Omega^-=\{w<0\}.$ Taking the one-parameter group of isometries $T_\theta(u,v,w) = (u\cos\theta - v \sin\theta, u\sin\theta + v \cos\theta, w), \theta\in\R$ and the isometry $\Psi(u,v,w)=(u,-v,-w),$ we can check that each $T_{\theta}$ preserves both $\Omega^+$ and $\Omega^-$, while $\Psi$ reverses them. Also, given a point $p\in\Sigma=\mathbb D\times \{0\},$ we have $p=(r\cos\phi, r\sin\phi,0)$ for some $0\leq r<1$, then taking $\theta=-2\phi,$ we obtain $T_{-2\phi}(p)=\Psi(p).$
\end{enumerate}

Therefore, the hypotheses of Theorem \ref{1/2 criterion} are satisfied in each case and, consequently, both complementary domains of $\Sigma$ have the $\frac12$-property.
\end{proof}

\section*{Acknowledgements}
Carolina Ruviaro is grateful to Barbara Nelli for her hospitality in L'Aquila, Italy, where part of this work was carried out. Carolina Ruviaro was financed in part by the Coordenação de Aperfeiçoamento de Pessoal de Nível Superior - Brasil (CAPES) - Finance Code 001, FAPERJ - Fundação Carlos Chagas Filho de Amparo à Pesquisa do Estado do Rio de Janeiro, Processo SEI-260003/001431/2026 and Istituto Nazionale di Alta Matematica Francesco Severi (INdAM).
This paper was also partially prepared while Barbara Nelli was visiting Princeton University, to which she is grateful for its kind hospitality. Barbara Nelli was partially supported by the PRIN 2022-2022AP8HZ9 and is a member of GNSAGA (INdAM).

\bibliographystyle{plain}
\bibliography{bibliography.bib}
\end{document}